\documentclass{amsart}
\usepackage{amsfonts}
\usepackage{graphicx}
\usepackage{amscd}
\usepackage{amsmath}
\usepackage{amssymb}
\usepackage{stmaryrd} 

\makeatletter
\@namedef{subjclassname@2010}{%
  \textup{2010} Mathematics Subject Classification}
\makeatother

\theoremstyle{plain}

\newtheorem{definition}{\bf Definition}
\newtheorem{lemma}{\bf Lemma}

\newtheorem{proposition}{\bf Proposition}

\newtheorem{conjecture}{\bf Conjecture}
\newtheorem{theorem}{\bf Theorem}

\theoremstyle{definition}

\numberwithin{equation}{section}

\title[Critical spaces]{On critical spaces for compact manifolds with weakly harmonic Weyl tensor}

\author{H. Baltazar$^\ast$}
\author{J. Carvalho}
\author{E. Viana}

\address[H. Baltazar]{Departamento de Matem\'{a}tica, Universidade Federal do Piau\'{\i}\\
64049-550 Te\-re\-si\-na, Piau\'{\i}, Brazil.}
\email{halyson@ufpi.edu.br}

\address[J. Carvalho]{Departamento de Matem\'{a}tica, Universidade Federal do Piau\'{\i}\\
64049-550 Te\-re\-si\-na, Piau\'{\i}, Brazil.}
\email{joaovictordesousacarvalho12@ufpi.edu.br}

\address[E. Viana]{Instituto Federal de Educa\c c\~ao, Ci\^encia e Tecnologia do Cear\'a - Campus Caucaia\\
	61609-090 Caucaia/CE, Brazil. }
\email{emanuel.mendonca@ifce.edu.br}

\thanks{$^\ast$ Corresponding author.}

\begin{document}

\newcommand{\spacing}[1]{\renewcommand{\baselinestretch}{#1}\large\normalsize}
\spacing{1.2}

\begin{abstract}
In this paper we establish new rigidity results concerning critical metrics of the volume functional and critical metrics of the total scalar curvature functional under certain appropriate constraints in the behavior of the Weyl curvature tensor.  
\end{abstract}

\maketitle

\section{Introduction}\label{intro}

In this article we are interested in studying two critical spaces of great relevance to the field of geometric analysis. The first one is the critical point of the total scalar curvature functional restricted to the space $\mathcal{C},$ in short CPE metrics, where $\mathcal{C}$ is the space of the smooth metrics $g$ on a given connected, compact manifold without boundary $M^{n}$ ($n\geq3$) with constant scalar curvature and unitary volume, to be more precise, such functional is defined as follows
$$\mathcal{R}(g)=\int_{M}R_{g}dM_{g}.$$ 
An important fact is that, when restricted to $\mathcal{M},$ space of Riemannian metrics on $M^{n}$ of unitary volume, we obtain precisely the Einstein metrics as critical points of $\mathcal{R},$ see \cite{besse} Chapter 4. 

The study of critical points of the functional $\mathcal{R}$ restricted to set $\mathcal{C}$ has become a challenge. In fact, in the early 1980s it was conjectured that such critical points must be Einstein. Moreover, the Euler-Lagrange equation associated to this critical point is given by
\begin{equation}\label{cpeEquation}
-(\Delta f)g+Hessf-fRic=Ric-\frac{R}{n}g,
\end{equation} 
for some smooth function $f$ defined on $M^{n},$ where $Ric$, $R,$ $\Delta$ and $Hess$ stand, respectively, for the Ricci tensor, the scalar curvature, the Laplacian operator and the Hessian form on $(M^{n},g)$. Thus, if a non-trivial solution $(M^{n},g,f),$ which means that $f$ is non constant, is Einstein, we can apply the Obata's result (see \cite{Obata}) to deduce that the manifold is isometric to a standard sphere. The conjecture appears initially in \cite{besse} and we would like to present this problem in the following way.

\begin{conjecture}[CPE Conjecture]
A CPE metric is always Einstein.
\end{conjecture}

Among the partial results on the CPE conjecture, we would like to highlight only those that are related to our paper, that is, articles involving the Weyl curvature tensor. Thus, the conjecture holds under the following geometric conditions:
\begin{itemize}
\item Locally conformally flat (Lafontaine \cite{lafontaine}; Chang-Hwang-Yun \cite{CHY12});
\item ${\rm div}\,W=0$ (Yun-Chang-Hwang \cite{Yun14,Yun16});
\item Bach-flat (Qing-Yuan \cite{QY});
\item $n=4$ and $W^{+}=0$ (Barros-Ribeiro \cite{BR14});
\item $n=4$ and ${\rm div}\,W^{+}=0$ (Barros-Leandro-Ribeiro \cite{BLR15});
\item $n\geq5$ and $\iota_{\nabla f}W=0$ (Baltazar-Barros-Batista-Viana \cite{BBBV}).
\end{itemize}  

For what follows, we recall that the Weyl tensor $W$ is weakly harmonic if, for a suitable potential function $f$ on $M$, ${\rm div}\,W(\cdot\,,\,\cdot\,,\,\nabla f)=0,$  where ${\rm div}$ is the formal divergence defined for any $(0,4)$-tensor $S$ by
$${\rm div}\,S(X_{1},X_{2},X_{3})=trace_{g}\{(Y,Z)\mapsto\nabla_{Y}S(Z,X_{1},X_{2},X_{3})\},$$
where $g$ is the metric in $M^{n}.$ In terms of coordinates, the weakly harmonic Weyl condition is expressed as
 $$\nabla_{i}W_{ijkl}\nabla_{l}f=0.$$

It is worth to point out that if $(M^{n},g)$ is either locally conformally flat or Einstein, then $(M^{n},g)$ has  weakly harmonic Weyl tensor. Actually, it is not difficult to check that the harmonicity of Weyl tensor (${\rm div}\,W=0$) as well as the parallelism of Ricci tensor ($\nabla Ric=0$) implies that $M$ must have weakly harmonic Weyl tensor. From these comments, it is natural to ask which geometric implications have the assumption of the weak harmonicity of the Weyl tensor on a CPE metric. Here, inspired in \cite{HY18} were the authors studied rigidity results on gradient shrinking and steady Ricci solitons with weakly harmonic Weyl tensor, we shall use this condition to obtain our first result. 

\begin{theorem}\label{CPEweaklyW}
The CPE Conjecture is true for $n$-dimensional ($n\geq4$) manifolds satisfying the weakly harmonic Weyl tensor condition.
\end{theorem}

Since the Weyl tensor vanishes in three-dimensional case we establish the following, where $C$ is Cotton tensor.

\begin{theorem}\label{CPEweaklyW3D}
The CPE conjecture is true for $3$-dimensional manifolds satisfying $C(\nabla f\,,\,\cdot\,,\,\cdot)=0$.
\end{theorem}

Continuing, the second structure that we would like to discuss here is the well-known critical metric of the volume functional constrained to the space of metrics of constant scalar curvature on a given compact Riemannian manifold $(M^{n},g)$ with prescribed boundary metric. This study began with the articles by Miao and Tam \cite{miaotam09,miaotam11} and the authors were be able to deduce a necessary and sufficient condition for a metric to be a critical metric of the volume functional.  Here, following the terminology used in \cite{BBBV,balt18,BDR} these metrics will be called Miao-Tam critical metrics and its definition is described below.
\begin{definition}
A Miao-Tam critical metric is a $3$-tuple $(M^{n},g,f),$ where $(M^{n},g)$ is a compact Riemannian manifold of dimension at least three with a smooth boundary $\partial M$ and $f:M\rightarrow\mathbb{R}$ is a nonnegative smooth function such that $f^{-1}(0)=\partial M$ satisfying the overdetermined-elliptic system 
\begin{equation}\label{mtEquation}
	-(\Delta f) g+Hessf-f Ric=g.
\end{equation} 
\end{definition}

In \cite{miaotam11} the authors investigated warped product critical metrics and they were be able to prove that a locally conformally flat Miao-Tam critical metric is either isometric to
\begin{itemize}
\item[(i)] $(I\times N,ds^{2}+r^{2}h)$ where $I$ is a finite interval of $\mathbb{R}$ containing the origin $0$, $(N,h)$ is a compact manifold without boundary with constant sectional curvature $\kappa_{0},$ $r$ is a positive function on $I$ satisfying $r'(0)=0$ and  
$$r''+\frac{R}{n(n-1)}r=ar^{1-n}$$
for some constant $a>0,$ and $\kappa_{0}$ satisfies the equation
$$(r')^{2}+\frac{R}{n(n-1)}r^{2}+\frac{2a}{n-2}r^{2-n}=\kappa_{0};$$
or 
\item[(ii)] a geodesic ball in a simply connected space form $\mathbb{R}^{n},$ $\mathbb{H}^{n},$ $\mathbb{S}^{n}$;
or 
\item[(iii)] $(M^{n},g)$ is covered by one of the above mentioned warped products in item (i) with a covering group $\mathbb{Z}_{2}.$
\end{itemize}

Inspired in \cite{miaotam11,BDR}, the first author, Batista and Bezerra in \cite{BBB23}, showed the equivalence between Bach-flat metrics and harmonic Weyl metrics assuming that $g$ is a Miao-Tam critical metric. In fact, a critical metric satisfying either the Bach-flat condition or the harmonicity of the Weyl tensor must be equal to one of the items (i) or (ii) or (iii), with the detail that the fibers of the warped product of item (i) must be Einstein instead of having constant sectional curvature. 

Here, we shall employ Grönwall's inequality to establish the classification of Miao–Tam critical metrics under the weakly harmonic Weyl tensor condition. More precisely, we establish the following result.

\begin{theorem}\label{MTweaklyW}
 Let $(M^{n},g,f)$, $n\geq5$, be a Miao-Tam critical metric satisfying the weakly harmonic Weyl tensor condition. Then $(M^{n},g)$ is either isometric to $(I\times N,ds^{2}+r^{2}h)$ where $I$ is a finite interval of $\mathbb{R}$ containing the origin $0$, $(N,h)$ is a compact Einstein manifold without boundary with $Ric=(n-2)\kappa_{0}h,$ for some constant $\kappa_{0},$ $r$ is a positive warped function on $I$ satisfying $r'(0)=0$ and 
 $$r''+\frac{R}{n(n-1)}r=ar^{1-n}$$
for some constant $a>0,$ and $\kappa_{0}$ satisfies the equation
$$(r')^{2}+\frac{R}{n(n-1)}r^{2}+\frac{2a}{n-2}r^{2-n}=\kappa_{0};$$
or a geodesic ball in a simply connected space form $\mathbb{R}^{n},$ $\mathbb{H}^{n},$ $\mathbb{S}^{n}$; or $(M^{n},g)$ is covered by one of the above mentioned warped products having $\mathbb{Z}_{2}$ as its covering group. 
\end{theorem}

Motived by the last result, it is natural to ask what occurs in lower dimension. In this case, we get the following rigidity result.

\begin{theorem}\label{MTweaklyW34}
Let $(M^{n},g,f),$ with $n=3$ or $4,$ be a Miao-Tam critical metric sa-tisfying $C(\nabla f\,,\,\cdot\,,\,\cdot)=0$. Then $(M^{n},g)$ is locally conformally flat manifold and therefore isometric to one of the manifolds described in above items (i), (ii), or (iii).
\end{theorem}

The structure of this paper is as follows: Section \ref{Definitions} provides an overview of the essential concepts related to the main tensors in Riemannian geometry, together with the equations of the definitions presented in the previous section in terms of coordinates and a divergence formula. The Section \ref{lemmas} consists of results that will be used in the proof of Theorem \ref{thm5} contained in the last section of this work.

\section{Background}\label{Definitions}

We begin by introducing some classical notions and objects we will be dealing with in the sequel.

In the study of curvature for a Riemannian manifold $(M^n,\,g),\,n\ge 3,$ there are some special tensors that we would like to report here. The first one is the Weyl tensor $W$ which is defined by the following decomposition formula
\begin{eqnarray}\label{weyl}
W_{ijkl}&=&R_{ijkl}-\frac{1}{n-2}\big(R_{ik}g_{jl}+R_{jl}g_{ik}-R_{il}g_{jk}-R_{jk}g_{il}\big) \nonumber\\
 &&+\frac{R}{(n-1)(n-2)}\big(g_{jl}g_{ik}-g_{il}g_{jk}\big),
\end{eqnarray}
where $R_{ijkl}$ stands for the Riemann curvature tensor. With a straightforward computations, we can see that the Weyl tensor shares the symmetries of the curvature tensor and vanishes in three dimension. 

Moreover, an interesting fact about this tensor is the direct relation with Riemannian manifolds  that are locally conformally flat. Indeed, a Riemannian manifold $(M^{n},g)$ is  locally conformally flat if and only if 
\begin{itemize}
\item[(1)] for $n\geq4,$ the Weyl tensor vanishes,
\item[(2)] for $n=3,$ the Cotton tensor vanishes,
\end{itemize} 
where the Cotton tensor $C$ is defined by
\begin{equation}\label{cotton}
\displaystyle{C_{ijk}=\nabla_{i}R_{jk}-\nabla_{j}R_{ik}-\frac{1}{2(n-1)}\big(\nabla_{i}Rg_{jk}-\nabla_{j}R g_{ik}).}
\end{equation}
Note that $C_{ijk}$ is skew-symmetric in the first two indices and trace-free in any two indices. In addition, the tensor $C$ satisfies a cyclic property, that is,  
\begin{equation}\label{Caux}
C_{ijk}+C_{jki}+C_{kij}=0.
\end{equation}
These two above tensors, $C$ and $W,$ are related as follows
\begin{equation}\label{cottonwyel}
\displaystyle{C_{ijk}=-\frac{(n-2)}{(n-3)}\nabla_{l}W_{ijkl},}
\end{equation}provided $n\ge 4.$

In the sequel, we consider the Bach tensor  which was introduced by Bach \cite{bach} in the study of conformal relativity. It is defined in terms of the components of the Weyl tensor as follows
\begin{equation}
\label{bach} B_{ij}=\frac{1}{n-3}\nabla_{k}\nabla_{l}W_{ikjl}+\frac{1}{n-2}R_{kl}W_{ikjl},
\end{equation}
for $n\geq4.$ Using (\ref{cottonwyel}) it is immediate to observe the following identity 
\begin{equation}\label{bacha}
(n-2)B_{ij}=\nabla_{k}C_{kij}+W_{ikjl}R_{kl}.
\end{equation}
We say that a Riemannian manifold $(M^n,g)$ is Bach-flat when $B_{ij}=0.$ In addition, if $n=3$ the Bach tensor is defined by
$$B_{ij}=\nabla_{k}C_{kij}.$$
For our purpose, it is worth reporting the following formula for the divergence of the Bach tensor
\begin{equation}\label{lemaBACH}
\nabla_{i}B_{ij}=\frac{n-4}{(n-2)^{2}}C_{jks}R_{ks}.
\end{equation}
We refer reader to \cite[Lemma 5.1]{CaoChen}, for its proof.

In order to unify both structures described in the introduction, we summarize equations (\ref{cpeEquation}) and (\ref{mtEquation}) by writing, in terms of coordinates, 
\begin{equation}\label{eq:tensorial}
-(\Delta f) g_{ij}+\nabla_{i}\nabla_{j}f-fR_{ij}=\lambda g_{ij},
\end{equation}
where $\lambda$ is a constant. Notice that if $\lambda=-R/n$ and changing $f$ by $f+1$ we obtain the fundamental equation of a CPE metric and for $\lambda=1$ we trivially obtain the Miao-Tam equation. From now on, our computations will be done using equation (\ref{eq:tensorial}), which is well-known in the literature as the fundamental equation of a $V$-static metric, see for instance, Corvino, Eichmair and Miao in \cite{CEM}. Furthermore, in \cite{CEM}, the authors proved that a manifold satisfying (\ref{eq:tensorial}) must have constant scalar curvature, see \cite[Proposition 2.1]{CEM} for more details.

Tracing (\ref{eq:tensorial}) we have
\begin{equation}\label{eqtrace}
\Delta f+\frac{R}{n-1}f+\frac{\lambda n}{n-1}=0.
\end{equation}
In addition, by using (\ref{eq:tensorial}) and (\ref{eqtrace}) it is easy to obtain that 
$$f\mathring{Ric}=\mathring{Hess}f,$$
where $\mathring{S}$ stands for the traceless of $S.$

Now, we will remember the following auxiliary $3$-tensor defined, for instance, in \cite{BBBV,balt18},
\begin{eqnarray}\label{TensorT}
T_{ijk}&=&\frac{n-1}{n-2}(R_{ik}\nabla_{j}f-R_{jk}\nabla_{i}f)-\frac{R}{n-2}(g_{ik}\nabla_{j}f-g_{jk}\nabla_{i}f)\nonumber\\
&&+\frac{1}{n-2}(g_{ik}R_{js}\nabla_{s}f-g_{jk}R_{is}\nabla_{s}f).
\end{eqnarray}
It is not difficult to verify that the tensor $T_{ijk}$ is related to the Cotton tensor and the Weyl tensor by
\begin{equation}\label{CTW}
fC_{ijk}=T_{ijk}+W_{ijkl}\nabla_{l}f.
\end{equation}

In \cite{BBB23} the authors deduce a important formula in the study of Miao-Tam critial metrics under Bach-flat assumption, see \cite[Lemma 2.2]{BBB23} for more details. Proceeding with similar steps, it is not difficult to verify that the same formula becomes true for a CPE metric, namely,
\begin{equation}\label{Bachaux}
(n-2)fB_{ij}=\nabla_{k}T_{kij}+\frac{n-3}{n-2}C_{jki}\nabla_{k}f+C_{ikj}\nabla_{k}f.
\end{equation}

Next, let us remember the follows divergence formula obtained in \cite{balt18}, see Theorem 1.4 for more details.
\begin{proposition}\label{divfRIC}
Let $(M^{n},g,f,\lambda)$ be a connected, smooth Riemannian manifold and $f$ is a smooth function on $M^{n}$ satisfying  (\ref{eq:tensorial}). Then we have
\begin{eqnarray*}
\frac{1}{2}{\rm div}(f\nabla|Ric|^{2})&=&\left(|\nabla Ric|^{2}+\frac{n-2}{n-1}|C_{ijk}|^{2}\right)f+\frac{\lambda n}{n-1}|\mathring{Ric}|^{2}\\
&&+\left(\frac{2R}{n-1}|\mathring{Ric}|^{2}+\frac{2n}{n-2}tr(\mathring{Ric}^{3})\right)f\\
&&-2fW_{ijkl}R_{ik}R_{jl}-\frac{n-2}{n-1}C_{ijk}W_{ijkl}\nabla_{l}f,
\end{eqnarray*}
where $(\mathring{Ric}^{3})_{ij}$ is the $2$-tensor defined by  $(\mathring{Ric}^{3})_{ij}=\mathring{R}_{ik}\mathring{R}_{kl}\mathring{R}_{lj}.$
\end{proposition}

To conclude this section, we will introduce a fundamental ingredient for deriving our main results: the well-konwn Gr\"onwall (or Gr\"onwall-Bellman) inequality.  This inequality is a result from the theory of ordinary differential equations, primarily used to establish estimates for solutions, as well as to demonstrate uniqueness and continuous dependence on initial conditions.

There are two main versions: the integral form and the differential form. For our article, the differential form is sufficient.

\begin{lemma}
	Let $u\in C^{1}([0,T])$ be nonnegative and $h\in C([0,T]).$ If $u'(t)\leq h(t)u(t),$ then 
	$$u(t)\leq u(0)exp(\int_{0}^{t}h(s)ds), \qquad 0\leq t\leq T.$$
	In particular, if $u'\leq Ku$ for a constant $K$ and $u(0)=0,$ then $u\equiv0$.
	\end{lemma}
For its proof see \cite[Theorem 1.12]{Tao}, see also \cite{Evans} Appendix B, Section B.2(j).

\section{Key Lemmas}\label{lemmas}

Firstly, we observe that critical metrics satisfying the weakly harmonic Weyl tensor condition must have $\nabla f$ as eigenvector for the Ricci tensor at a regular point $q\in M$. To show this, using (\ref{cottonwyel}), the weakly harmonic Weyl tensor assumption means that $C(\nabla f\,,\,\cdot\,,\,\cdot)=0.$ As consequence, by Eq. (\ref{Caux}), it is immediate that 
$$C(\cdot\,,\,\cdot\,,\,\nabla f)=0.$$
Furthermore, by expression $(\ref{CTW}),$ we obtain the following property for the auxiliary tensor $T$
\begin{equation}\label{Tnablaf}
T(\cdot\,,\,\cdot\,,\,\nabla f)=fC(\cdot\,,\,\cdot\,,\,\nabla f)-W(\cdot\,,\cdot\,,\,\nabla f\,,\,\nabla f)=0.
\end{equation}

For our purpose, let us consider an orthonormal frame $\{e_{1},\ldots,e_{n}\}$ diagonalizing the Ricci tensor at a point $q\in M^{n}$, in this case we have $Ric(e_{i})=\alpha_{i}e_{i}.$ Thus, by (\ref{TensorT}) and (\ref{Tnablaf}), we have that 
$$0=(T_{ijk}\nabla_{k}f)|_{q}=(\alpha_{i}-\alpha_{j})\nabla_{i}f\nabla_{j}f.$$ 
To conclude, taking the non-empty set $L=\{i;\nabla_{i}f\neq0\}$ to obtain $\alpha_{i}=\alpha,$   $\forall\;i\in L,$ and consequently,
$$Ric(\nabla f)=\sum_{i\in L}\nabla_{i}f\alpha_{i}e_{i}=\alpha\nabla f.$$
This completes the proof of the claim.

Now, we will have a sequence of results inspired by articles \cite{BBBV,BBB23,Yun14} and \cite{Yun16}. In order to state the main result of this section, let us consider a regular point $q\in M^{n}$ and an orthonormal frame $\{e_{1},\ldots,e_{n}\}$ in a neighborhood of $q$ such that $e_{1}=-\frac{\nabla f}{|\nabla f|}.$ With this consideration in mind, we obtain the 
 
\begin{lemma} \label{lemmaKey}
Let $(M^{n},g,f,\lambda)$ be a connected, smooth Riemannian manifold and $f$ is a smooth function on $M^{n}$ satisfying  (\ref{eq:tensorial}). Suppose that $C_{ijk}\nabla_{j}f=0.$ Then, at any regular point of $f$, we have:
\begin{itemize}
\item[(1)] $\left(\dfrac{n-2}{n-1}\right)^{2}|\tilde{W}|^{2}=|\mathring{Ric}|^{2}-\dfrac{n}{n-1}\mathring{R}_{11}^{2},$ where $\tilde{W}_{ik}=W_{i1k1}$ with $i,k\geq 2.$
\vspace{0.2cm}

\item[(2)] $\mathring{R}_{11}^{2}\Delta f-2f\mathring{R}_{11}|\mathring{Ric}|^{2}=-\dfrac{\Delta f}{n}|\mathring{Ric}|^{2}-f\,tr(\mathring{Ric}^{3})-\dfrac{1}{2}\nabla f(|\mathring{Ric}|^{2})$.
\vspace{0.2cm}

\item[(3)] $|\mathring{Ric}|^{2}\Delta f -\dfrac{n}{n-2}f\,tr(\mathring{Ric}^{3})+\dfrac{1}{2}\nabla f(|\mathring{Ric}|^{2})=-(n-2)f\langle B,Ric\rangle.$ 
\end{itemize}
\end{lemma}
\begin{proof}
To begin with, for $i,k\geq2,$ we may use (\ref{TensorT}) and our hypothesis on Cotton tensor to deduce
\begin{eqnarray*}
0&=&fC_{ijk}\nabla_{j}f=T_{ijk}\nabla_{j}f+W_{ijkl}\nabla_{j}f\nabla_{l}f\\
&=& \frac{n-1}{n-2}R_{ik}|\nabla f|^{2}-\frac{R}{n-2}g_{ik}|\nabla f|^{2}+\frac{1}{n-2}R_{11}g_{ik}|\nabla f|^{2}+W_{ijkl}\nabla_{j}f\nabla_{l}f\\
&=&\frac{n-1}{n-2}\left[\mathring{R}_{ik}+\frac{1}{n-1}\mathring{R}_{11}g_{ik}\right]|\nabla f|^{2}+W_{i1k1}|\nabla f|^{2},
\end{eqnarray*}
i.e.,
\begin{equation}\label{WijTilde}
\frac{n-2}{n-1}\tilde{W}_{ik}=-\mathring{R}_{ik}-\frac{1}{n-1}\mathring{R}_{11}g_{ik}.
\end{equation}
Now, with a direct computation using the above expression, we have that
\begin{eqnarray*}
\left(\frac{n-2}{n-1}\right)^{2}|\tilde{W}|^{2}&=&\sum_{i,k\geq2}\left(\mathring{R}_{ik}+\frac{1}{n-1}\mathring{R}_{11}g_{ik}\right)^{2}\\
&=& (|\mathring{Ric}|^{2}-\mathring{R}_{11}^{2})-\frac{2}{n-1}\mathring{R}_{11}^{2}+\frac{1}{n-1}\mathring{R}_{11}^{2}\\
&=& |\mathring{Ric}|^{2}-\frac{n}{n-1}\mathring{R}_{11}^{2},
\end{eqnarray*}
and this proves the first item.

For the second item, we start using (\ref{cotton}), (\ref{eq:tensorial}) and our hypothesis to deduce
\begin{eqnarray*}
\frac{1}{2}\nabla f(|\mathring{Ric}|^{2})&=&\nabla_{k}f\nabla_{k}\mathring{R}_{ij}\mathring{R}_{ij}\\
&=&\mathring{R}_{ij}\nabla_{k}f(\nabla_{i}\mathring{R}_{kj}+C_{kij})\\
&=&\mathring{R}_{ij}(\nabla_{i}(\mathring{R}_{kj}\nabla_{k}f)-\nabla_{i}\nabla_{k}f\mathring{R}_{kj})\\
&=&\mathring{R}_{ij}\nabla_{i}(\mathring{R}_{11}\nabla_{j}f)-(\lambda+\Delta f)|\mathring{Ric}|^{2}-f\mathring{R}_{ij}\mathring{R}_{kj}R_{ik},
\end{eqnarray*}
which can be written as 
\begin{eqnarray}\label{eqNablafRIC}
\frac{1}{2}\nabla f(|\mathring{Ric}|^{2})&=&\mathring{R}_{11}\langle\nabla f, \nabla\mathring{R}_{11}\rangle +f\mathring{R}_{11}|\mathring{Ric}|^{2}-\left(\lambda+\Delta f+\frac{Rf}{n}\right)|\mathring{Ric}|^{2}-f\,tr(\mathring{Ric}^{3})\nonumber\\
&=&\mathring{R}_{11}\langle\nabla f, \nabla\mathring{R}_{11}\rangle +f\mathring{R}_{11}|\mathring{Ric}|^{2}-\frac{\Delta f}{n}|\mathring{Ric}|^{2}-f\,tr(\mathring{Ric}^{3}).
\end{eqnarray}
To finalize, just observe that
\begin{eqnarray}\label{auxr11}
\langle \nabla f,\nabla\mathring{R}_{11}\rangle&=&\nabla_{i}(\mathring{R}_{11}\nabla_{i}f)-\mathring{R}_{11}\Delta f\nonumber\\
&=&\nabla_{i}(\mathring{R}_{ij}\nabla_{j}f)-\mathring{R}_{11}\Delta f\nonumber\\
&=&\mathring{R}_{ij}\nabla_{i}\nabla_{j}f-\mathring{R}_{11}\Delta f\nonumber\\
&=&f|\mathring{Ric}|^{2}-\mathring{R}_{11}\Delta f
\end{eqnarray}
and replace this in (\ref{eqNablafRIC}), we obtain the item (2).

In order to get the next item, we invoke the expression of Laplacian of the squared norm  of Ricci curvature considering an arbitrary manifold with constant scalar curvature (see \cite{BBB23}), i.e.,
\begin{eqnarray*}
\frac{1}{2}\Delta|Ric|^{2}&=&|\nabla Ric|^{2}+\nabla_{p}C_{pij}R_{ij}-W_{ijkl}R_{ik}R_{jl}
+\frac{R}{n-1}|\mathring{Ric}|^{2}+\frac{n}{n-2}tr(\mathring{Ric}^{3}).
\end{eqnarray*}

Combining this last expression with Proposition~\ref{divfRIC}, we have that 
\begin{eqnarray*}
\frac{1}{2}\nabla f(|Ric|^{2})&=&\frac{1}{2}{\rm div}(f\nabla|Ric|^{2})-\frac{f}{2}\Delta|Ric|^{2}\\
&=&\frac{n-2}{n-1}(f|C_{ijk}|^{2}-C_{ijk}W_{ijkl}\nabla_{l}f)+\left(\frac{\lambda n}{n-1}+\frac{Rf}{n-1}\right)|\mathring{Ric}|^{2}\\
&&+\frac{n}{n-2}f\,tr(\mathring{Ric}^{3})-f(\nabla_{p}C_{pij}R_{ij}+W_{ijkl}R_{ik}R_{jl})\\
&=&\frac{n-2}{n-1}\langle C,T\rangle-\Delta f|\mathring{Ric}|^{2} +\frac{n}{n-2}f\,tr(\mathring{Ric}^{3})-(n-2)f\langle B,Ric\rangle,
\end{eqnarray*}
where in the last step we have used Eq. (\ref{CTW}) and the definition of Bach tensor. Now, taking into account with our hypothesis on Cotton tensor we immediately have $\langle C,T\rangle=0,$ and the third item is done.
\end{proof}

The next lemma will be important to deduce that $\tilde{W}|_{\partial M}=0,$ whenever $\lambda\neq0.$ In fact, we have established the follows identity envolving the norm of tensor $\tilde{W}.$

\begin{lemma}\label{tildeWzero}
	Let $(M^{n},g,f,\lambda)$ be a connected, smooth Riemannian manifold and $f$ is a smooth function on $M^{n}$ satisfying  (\ref{eq:tensorial}). Suppose that $C_{ijk}\nabla_{j}f=0.$ Then, at any regular point of $f$, we have:
	$$\frac{(n-2)^{2}}{n(n-1)}|\tilde{W}|^{2}\Delta f=f\left(-2\mathring{R}_{11}|\mathring{Ric}|^{2}+\frac{2(n-1)}{(n-2)}tr(\mathring{Ric}^{3})-(n-2)\langle B,Ric\rangle\right).$$
	Moreover, for $\lambda\neq0,$ $\tilde{W}|_{\partial M}=0.$ 
	\end{lemma}
\begin{proof}
	We may use  Lemma~\ref{lemmaKey} items 2 and 3, to get two expressions for $\nabla f(|\mathring{Ric}|^{2}),$ namely, 
	$$-\frac{1}{2}\nabla f(|\mathring{Ric}|^{2})=\left(\mathring{R}_{11}^{2}+\frac{1}{n}|\mathring{Ric}|^{2}\right)\Delta f+f(-2\mathring{R}_{11}|\mathring{Ric}|^{2}+tr(\mathring{Ric}^{3}))$$
	and 
	$$-\frac{1}{2}\nabla f(|\mathring{Ric}|^{2})=|\mathring{Ric}|^{2}\Delta f+f\left(-\frac{n}{n-2}tr(\mathring{Ric}^{3})+(n-2)\langle B,Ric\rangle\right),$$
	respectively, which after comparing both expressions and considering Lemma~\ref{lemmaKey} item 1,  we immediately obtain the desired identity. In particular, considering $\lambda\neq0$, it follows from (\ref{eq:tensorial}) that 
	$$\Delta f|_{\partial M}=-\frac{n\lambda}{n-1}\neq0,$$
	and $\tilde{W}$ is, obviously, zero on the boundary.
	\end{proof}

For our purposes, and  in order to use Gr\"onwall's inequality, an expression is needed for $\langle\nabla f,\nabla|\tilde{W}|^{2}\rangle.$ More precisely, we have that 

\begin{lemma} \label{KEYnablatildeW}
	Let $(M^{n},g,f,\lambda)$ be a connected, smooth Riemannian manifold and $f$ is a smooth function on $M^{n}$ satisfying  (\ref{eq:tensorial}). Suppose that $C_{ijk}\nabla_{j}f=0.$ Then, at any regular point of $f$, we have:
	$$\frac{1}{2}\nabla f(|\tilde{W}|^{2})=\left(\frac{n+1}{n-1}f\mathring{R}_{11}-\frac{1}{n}\Delta f\right)|\tilde{W}|^{2}+\frac{n-2}{n-1}ftr(\tilde{W}^{3}).$$
\end{lemma}
\begin{proof}
	Differentiating Lemma~\ref{lemmaKey} item 1 in the direction of $\nabla f$ and applying Lemma~\ref{lemmaKey} item 2 and (\ref{auxr11}), we obtain
	\begin{eqnarray}\label{AUXnablafTildeW}
		\frac{1}{2}\left(\frac{n-2}{n-1}\right)^{2}\nabla f(|\tilde{W}|^{2})&=&\frac{1}{2}\nabla f(|\mathring{Ric}|^{2})-\frac{n}{n-1}\mathring{R}_{11}\langle \nabla\mathring{R}_{11},\nabla f\rangle\nonumber\\
		&=&2f\mathring{R}_{11}|\mathring{Ric}|^{2}-ftr(\mathring{Ric}^{3})-\mathring{R}_{11}^{2}\Delta f- \frac{\Delta f}{n}|\mathring{Ric}|^{2}\nonumber\\
		&&-\frac{n}{n-1}\mathring{R}_{11}(f|\mathring{Ric}|^{2}-\mathring{R}_{11}\Delta f)\nonumber\\
		&=&\frac{n-2}{n-1}f\mathring{R}_{11}|\mathring{Ric}|^{2}-ftr(\mathring{Ric}^{3})-\frac{\Delta f}{n}\left(|\mathring{Ric}|^{2}-\frac{n}{n-1}\mathring{R}_{11}^{2}\right)\nonumber\\
		&=&\frac{n-2}{n-1}f\mathring{R}_{11}|\mathring{Ric}|^{2}-ftr(\mathring{Ric}^{3})-\frac{\Delta f}{n}\left(\frac{n-2}{n-1}\right)^{2}|\tilde{W}|^{2}.
		\end{eqnarray}
		By (\ref{WijTilde}), the endomorphism associated with $\mathring{Ric}$ is block diagonal with blocks $\mathring{R}_{11}$ and $-\frac{\mathring{R}_{11}}{n-1}I-\frac{n-2}{n-1}\tilde{W}$. Thus,
		 \begin{eqnarray*}
		 	tr(\mathring{Ric}^{3})&=&(\mathring{R}_{11})^{3}+tr\left(\left(-\frac{\mathring{R}_{11}}{n-1}I-\frac{n-2}{n-1}\tilde{W}\right)^{3}\right)\\
		 	&=&(\mathring{R}_{11})^{3}+(n-1)\left(\frac{-\mathring{R}_{11}}{n-1}\right)^{3}-3\frac{n-2}{n-1}\left(\frac{-\mathring{R}_{11}}{n-1}\right)^{2}tr(\tilde{W})\\
		 	&&+3\left(\frac{n-2}{n-1}\right)^{2}\left(\frac{-\mathring{R}_{11}}{n-1}\right)tr(\tilde{W}^{2})-\left(\frac{n-2}{n-1}\right)^{3}tr(\tilde{W}^{3})\\
		 	&=&\frac{n(n-2)}{(n-1)^{2}}(\mathring{R}_{11})^{3}-\frac{3\mathring{R}_{11}}{n-1}\left(\frac{n-2}{n-1}\right)^{2}|\tilde{W}|^{2}-\left(\frac{n-2}{n-1}\right)^{3}tr(\tilde{W}^{3}).
		 	\end{eqnarray*}
On the other hand, Lemma~\ref{lemmaKey} item 1 yields
$$\frac{n-2}{n-1}\mathring{R}_{11}|\mathring{Ric}|^{2}=\frac{n(n-2)}{(n-1)^{2}}(\mathring{R}_{11})^{3}+\left(\frac{n-2}{n-1}\right)^{3}\mathring{R}_{11}|\tilde{W}|^{2}.$$		 	
Subtracting these two expressions we obtain 
$$-tr(\mathring{Ric}^{3})+\frac{n-2}{n-1}\mathring{R}_{11}|\mathring{Ric}|^{2}=\frac{n+1}{n-1}\left(\frac{n-2}{n-1}\right)^{2}\mathring{R}_{11}|\tilde{W}|^{2}+\left(\frac{n-2}{n-1}\right)^{3}tr(\tilde{W}^{3}).$$
To conclude just combine this last equation with (\ref{AUXnablafTildeW}).
	\end{proof}

\section{Critical metrics with weakly harmonic Weyl tensor}\label{sectionweaklyW}
In this section, we show that critical metrics with weakly harmonic Weyl tensor must be Bach-flat. Our proof follows an approach different from those employed in \cite{BBBV,BBB23} to classify critical metrics under the 
zero radial Weyl curvature and harmonic Weyl tensor conditions. More precisely, by applying Gr\"onwall's 
inequality, we establish that the auxiliary tensor $\tilde{W}$ vanishes identically in a small neighborhood 
of the boundary.

Before proceeding with the proofs of our main results, we make some preliminary remarks concerning CPE metrics. Recall that the critical point equation can be written as 
$$Hessf=(1+f)\mathring{Ric}-\frac{Rf}{n(n-1)}g.$$
Thus, along the level set $\Sigma=\{f=-1\}$ we have
$$Hessf|_{\Sigma}=\frac{R}{n(n-1)}g.$$
Since the scalar curvature is positive, the Hessian of $f$ is positive definite at every point of $\Sigma,$ regardless of whether the point is regular or critical. 

It is worth recalling  that the case $\{f\geq-1\}$ was already settled by Hwang in \cite{Hwang20}. Hence, we may assume that there exists a point at which $f<-1$ and define the nonempty open subset
$$\Omega=\{x\in M; f(x)<-1\}\neq\emptyset.$$ 
With this in mind, since 
$$\Delta f=-\frac{R}{n-1}f$$
and $R>0,$ integrating over $M$, we obtain
$$\int_{M}fdM=0.$$
Since $f$ is nonconstant, it must assume both postive and negative values. In particular, there existe points in $M$ at which $f>-1.$ Consequently, by the connectedness of $M$, we conclude that $\Omega$ is a proper open subset of $M$  with nonempty boundary. By the continuity of $f$, we have
$$\partial\Omega\subseteq\{f=-1\}.$$
The next step is to show that every point of $\partial\Omega$ is a regular point of $f$. Let $p\in\partial\Omega$ and suppose,by contradition, that $\nabla f(p)=0.$ As previously observed, the critical point equation yields
$$Hessf(p)=\frac{R}{n(n-1)}g_{p}>0.$$
Consequently, $p$ is a strict local minimum of $f$. More precisely, in normal coordinates centered at $p$,  Taylor's expansion yields
\begin{eqnarray*}
	f(exp_{p}(v))&=&f(p)+df_{p}(v)+\frac{1}{2}Hessf_{p}(v,v)+o(|v|^{2})\\
	&=&-1+\frac{R}{2n(n-1)}|v|^{2}+o(|v|^{2}).
	\end{eqnarray*}
Here, $o(|v|^2)=r(v)$ denotes a remainder term satisfying
$$\lim_{v\to 0}\frac{r(v)}{|v|^2}=0.$$
Since $R>0$, there exist an open neighborhood $U$ of $p$ such that $f(x)>-1$ for every $x\in U\setminus\{p\}$. This implies that 
$$U\cap\Omega=\emptyset$$
which contradicts the fact that $p\in\partial\Omega.$ Therefore, every point of $\partial\Omega$ is a regular point of $f$.

Therefore, it is not necessary to establish that $-1$ is a regular value of $f.$ It suffices to restrict our attention to the boundary of the region $\{f<-1\}.$ Indeed, any critical point of $f$ on the level set $\{f=-1\}$ is a strict local minimum and, consequently, cannot belong to this boundary.

We are now in a position to construct a regular neighborhood for the proof of our main result. To this end, we fix a connected component $\Sigma_{0}\subseteq\partial\Omega.$ As we have already seen, $\Sigma_{0}$ is a compact regular hypersurface. Hence, for sufficiently small $\epsilon>0,$ we can construct a one-sided regular neighborhood $V_{\epsilon}$ of $\Sigma_{0},$ lying on the side where $f+1\geq0,$ such that 
$$V_{\epsilon}\subset\{0\leq f+1\leq\epsilon\}.$$
Moreover, by compactness and the regularity of $\Sigma_{0},$ we may assume that $|\nabla f|$ is bounded away from zero throughout $V_{\epsilon}.$ Notice that this neighborhood can be constructed by means of the  flow of the vector field 
$$X=\frac{\nabla f}{|\nabla f|^{2}}.$$
Indeed, along any iintegral curve $\gamma(t)$ of $X$, we have 
$$\frac{d}{dt}F(\gamma(t))=\langle\nabla f,X \rangle=1.$$
Therefore, if $\gamma(0)\in\Sigma_{0}$, then $f(\gamma(t))=t-1.$
In particular, the flow provides a foliation of $V_{\epsilon}$ by regular hypersurfaces contained in the level sets $\{f=t-1\},$ with $t\in[0,\epsilon].$ This construction provides the appropriate setting for the application of Gr\"onwall's inequality.

With these preliminary considerations in place, we are now in a position to state the key result that will enable us to complete the classification of CPE metrics and Miao-Tam critical metrics under the weakly harmonic Weyl tensor condition. More precisely, we establish the following result.

\begin{theorem}\label{thm5}
 Let $(M^{n}, g,f, \lambda),$ $n\geq4,$ be a critical space satisfying $\nabla_{i}W_{ijkl}\nabla_{l}f=0.$ Then $(M^{n},g)$ is Bach-flat.
\end{theorem}
\begin{proof}
	Taking into account the preliminary considerations concerning CPE metrics, we choose a  compact regular collar $V_{\epsilon}$ of $\Sigma_{0}$, with $\epsilon>0$  sufficiently small, such that $0\leq f\leq\epsilon$ on $V_{\epsilon}.$ In the case of the Miao-Tam critical metrics, we take $\Sigma_{0}$ to be an arbitrary connected component of the boundary, which is already known to be a regular hypersurface of the zero level set of $f$. Since $\tilde{W}$ is symmetric, if $\mu_{i}$ are its eigenvalues, we obtain
	$$|tr(\tilde{W}^{3})|\leq\sum_{i}|\mu_{i}|^{3}\leq\left(\sum_{i}\mu_{i}^{2}\right)^{3/2}=|\tilde{W}|^{3}.$$
	Combining this inequality with  Lemma~\ref{KEYnablatildeW} and recalling that $f\geq0$ on $V_{\epsilon},$ we have that 
	$$\nabla f(|\tilde{W}|^{2})\leq 2\left(\frac{n+1}{n-1}f|\mathring{R}_{11}|+\frac{|\Delta f|}{n}+\frac{n-2}{n-1}f|\tilde{W}|\right)|\tilde{W}|^{2}.$$
The coefficient on the right-hand side is continuous and hence bounded on the compact collar $V_{\epsilon}$. Therefore, there exist a uniform constant $c>0,$ such that
\begin{equation}\label{estimate:nablatildeW}
\nabla f(|\tilde{W}|^{2})\leq c|\tilde{W}|^{2}.
\end{equation}
To proceed, for $p\in\Sigma_{0},$ let $\gamma_{p}$ be the forward integral curve of $\nabla f$ starting at $p$. 
Along this curve, we have
$$\gamma'_{p}(t)=\nabla f(\gamma_{p}(t)), \qquad
\frac{d}{dt}f(\gamma_p(t))=|\nabla f|^2(\gamma_{p}(t))>0.$$
The regularity of the zero level and the flow-box theorem give a positive-side collar covered by these integral curves. Equivalently, the flow of $\nabla f/|\nabla f|^2$ parametrizes the collar by the value of $f$, it has the same oriented trajectories. Now, define 
$$h_{p}(t)=|\tilde{W}|^{2}(\gamma_{p}(t))$$ 
for all $t\geq0$ for which the trajectory remains in $V_{\epsilon}$. It follows from Lemma~\ref{tildeWzero} and (\ref{estimate:nablatildeW}) that 
$$h_{p}'(t)\leq ch_{p}(t),\qquad h_{p}(0)=0,\qquad h_{p}(t)\geq0.$$
We are now in a position to apply Gr\"onwall's inequality to deduce that
$$0\leq h_{p}(t)\leq e^{ct}h_{p}(0)=0.$$
Since $p\in\Sigma_{0}$ was arbitrarily chosen,  we conclude that $\tilde{W}=0$ vanishes identically throughout the collar $V_{\epsilon}$. It means that $W(\cdot\,,\nabla f\,,\,\cdot\,,\nabla f)=0$ on $V_{\epsilon}$. By the real analyticity  of the potential function $f$ and the metric $g$, see for instance \cite{Corvino,Morrey,Muller}, together with the connectedness of $M$, we immediately have 
$$W(\cdot\,,\nabla f\,,\,\cdot\,,\nabla f)=0$$
 on $M$.

Next, we use (\ref{CTW}) and the weakly harmonic Weyl tensor condition to deduce
$$|T_{ijk}|^{2}=f\langle C,T\rangle+\frac{2(n-1)}{n-2}W_{ijkl}\nabla_{l}fR_{ik}\nabla_{j}f=0,$$ 
which implies that $T=0.$ As a consequence, by formula (\ref{Bachaux}), we obtain that $M$ is a Bach-flat manifold, as desired
\end{proof}

\subsection{The conclusion of the proofs of Theorem~\ref{CPEweaklyW}, Theorem~\ref{CPEweaklyW3D}, Theorem~\ref{MTweaklyW} and Theorem~\ref{MTweaklyW34}}

\begin{proof}
We begin by observing that, in dimension $3$, the condition $C(\nabla f\,,\,\cdot\,,\,\cdot)=0$ implies that  $(M^3,g)$ must be conformally flat.   In fact, since the Weyl tensor vanishes identically in dimension 3,  it follows from Eq. (\ref{CTW}) that
$$fC_{ijk}\nabla_{j}f R_{ik}=T_{ijk}\nabla_{j}f R_{ik}.$$
Using the  skew-symmetry of the auxiliary tensor $T$ in its first two indices, together with (\ref{TensorT}), we obtain
$$fC_{ijk}\nabla_{j}f R_{ik}=\frac{1}{4}|T_{ijk}|^{2}.$$	
Then, our hypothesis implies $T\equiv0$ and returning for (\ref{CTW}) we deduce that $C=0.$ In particular, in the CPE case, we may invoke  Corollary~1.3 in \cite{Yun14} to conclude that 
$(M^{3},g)$ is isometric to a standard round sphere.

By Theorem~\ref{thm5}, we conclude that $(M^n,g)$ is  Bach-flat. Consequently, we may invoke Theorem~3.10 
in \cite{QY} and Theorem~2.6 in \cite{BBB23} to establish the CPE conjecture for $n\geq4$ and complete 
the classification of Miao-Tam critical metrics for $n\geq5$, respectively.

Finally, to complete the proof of Theorem~\ref{MTweaklyW34}, we recall that Barros, Di\'ogenes and Ribeiro Jr. established in \cite{BDR} that Bach-flat Miao-Tam critical metrics in dimensions $3$ and $4$ are locally conformally flat. Therefore, the desired conclusion follows from the classification of locally conformally flat critical metrics established by Miao and Tam in \cite{miaotam11}.

\end{proof}

\section*{Declarations}

\textbf{Funding.} The first author is partially supported by CNPq/Brazil [Grant: 420578/2025-0].

\textbf{Conflicts of Interest.} The authors declare that there has no conflicts of interest.

\textbf{Author Contributions.} All authors wrote the main manuscript text and reviewed the manuscript.

\textbf{Data Availability.} Not applicable.

\end{document}